%% file: main_ifac.tex
\documentclass{ifacconf}
\usepackage{natbib,amsmath,amssymb,bm,tikz,url}
\usetikzlibrary{arrows.meta,calc}
\newcommand{\Hc}{\mathcal H}
\newcommand{\R}{\mathbb R}
\newcommand{\ddt}{\frac{\mathrm d}{\mathrm dt}}
\newcommand{\ddts}{\tfrac{\mathrm d}{\mathrm dt}}
\newcommand{\dint}{\,\mathrm d}
\newcommand{\curl}{\operatorname{curl}}
\newcommand{\cC}{\mathcal C}
\newcommand{\cL}{\mathcal L}
\newcommand{\cR}{\mathcal R}
\newcommand{\ext}{\mathrm{ext}}
\newcommand{\Diss}{\mathcal D}
\begin{document}
\begin{frontmatter}
\title{Port-Hamiltonian Electromagnetics: Interconnecting Circuits, Cables and Fields}
\author[aff1]{Timo Reis}
\address[aff1]{Institut f\"ur Mathematik, Technische Universit\"at Ilmenau, Germany
(e-mail: timo.reis@tu-ilmenau.de)}
\begin{abstract}
We survey the port-Hamiltonian formulation and
interconnection of electrical circuits, transmission
lines and electromagnetic fields. The resulting models
involve differential-algebraic equations, partial
differential equations in different space dimensions
and partial differential-algebraic equations.
A common input-output framework allows us to describe
the exchange of power between these systems and to
establish energy balances for the coupled models.
We illustrate this approach by circuit-line coupling,
the interconnection of circuits with Maxwell's equations
and their magnetoquasistatic approximation, and the
interaction of radiating cables with electromagnetic
fields. Particular attention is paid to passivity and
well-posedness of the interconnected systems.
\end{abstract}
\end{frontmatter}

\section{Introduction}

\begin{figure*}[t]
\centering
\resizebox{\textwidth}{!}{\input{overview.tikz}}
\caption{Power entering the line (a, d) or the field (b, c).}
\label{fig:overview}
\end{figure*}
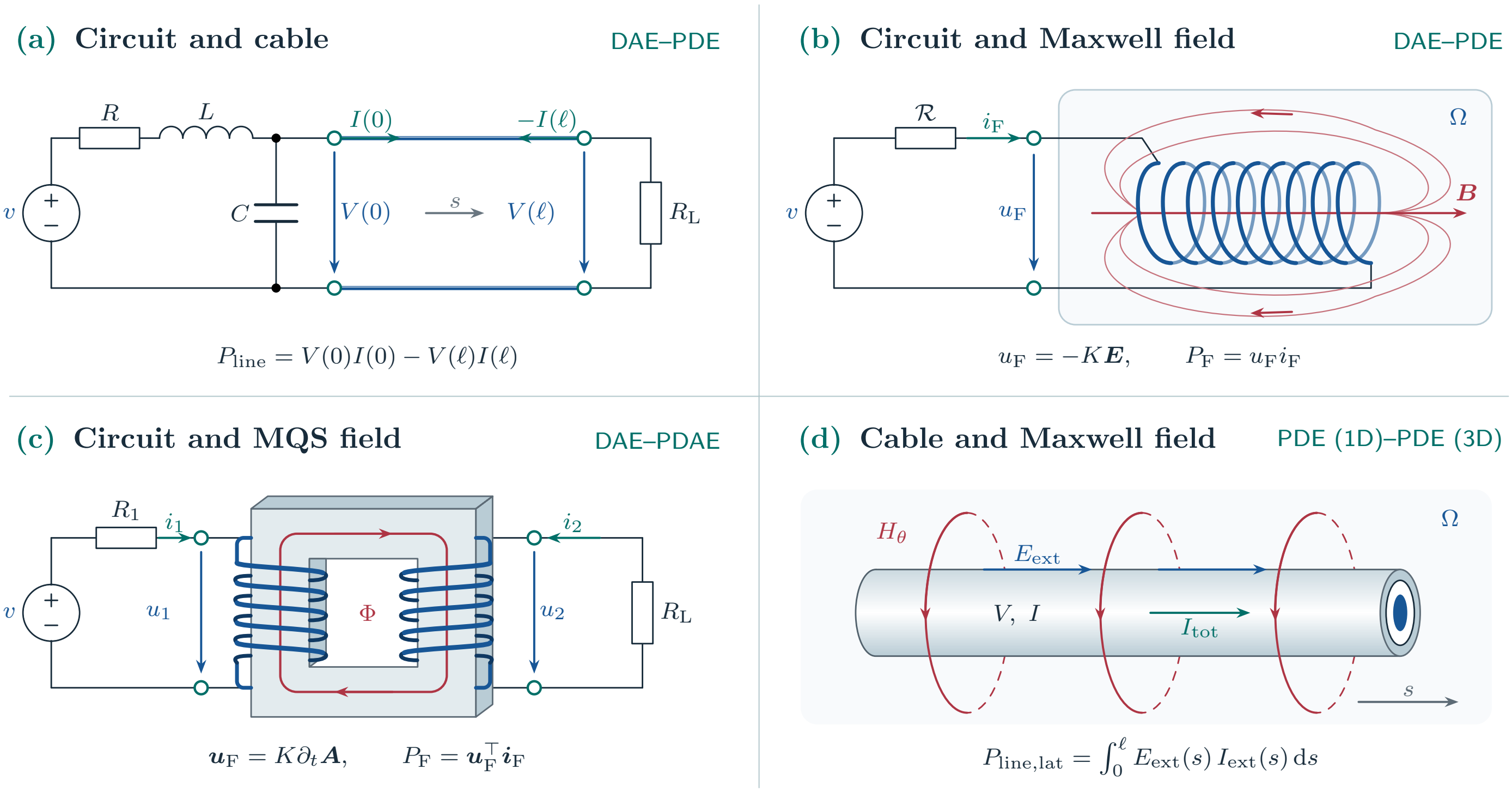

Electrical circuits, transmission lines and electromagnetic
fields interact in a variety of applications. Examples
include electrical networks containing transmission lines,
electromagnetic devices connected to external circuits
and radiating cables interacting with their surrounding
electromagnetic field, see Fig.~\ref{fig:overview}.

From a mathematical perspective, these couplings involve
different types of equations. Electrical circuits are
typically described by differential-algebraic equations
(DAEs), whereas transmission lines and electromagnetic
fields are governed by partial differential equations
(PDEs) in one and three space dimensions, respectively.
Quasistatic approximations may additionally give rise to
partial differential-algebraic equations (PDAEs).

A common feature of these couplings is the exchange of
power between the subsystems. This naturally suggests a
port-Hamiltonian formulation, whose structure is preserved
under power-conserving interconnection \citep{cervera}.

Building on \citet{shaft,bartel}, we describe these couplings in input-output form. \citet{altmann} develop an energy-based approach to coupling spatially discretised magnetoquasistatic fields to circuits. We study continuous models, including the full Maxwell equations, and examine when the power balance yields estimates for the external outputs.

\section{Power-conserving interconnection}
For finite-dimensional systems we follow the input-output formulation of \citet[Chapters~1 and~4]{book}. We work over the reals. The input $u$ and output $y$ form a port with incoming power $y^\top u$. Consider
\begin{equation}\label{ph}
\begin{aligned}
\ddts Ez&=J(Ez)e(z)-r(Ez,e(z))+B(Ez)u,\\
y&=B(Ez)^\top e(z).
\end{aligned}
\end{equation}
Here $E\in\R^{n\times n}$ may be singular, $z$ is an auxiliary variable and $x=Ez$ is the state. All identities below are understood on the domains of the constitutive functions. The matrix $J(x)$ is skew-symmetric, and $r$ is resistive in its second argument, i.e.,
$w^\top r(x,w)\geq0$. The continuously differentiable generalised Hamiltonian $\widetilde{\Hc}$ satisfies
\[
\nabla\widetilde{\Hc}(z)=E^\top e(z).
\]
Thus, for sufficiently regular solutions, the chain rule gives the power balance equation
\[
\ddts\widetilde{\Hc}(z)
=e(z)^\top\ddts Ez
=-e(z)^\top r(Ez,e(z))+y^\top u.
\]
For $E=I$ we recover the ordinary port-Hamiltonian formulation with $e=\nabla\widetilde{\Hc}$.

If $\widetilde{\Hc}$ is nonnegative, the system is
passive with storage function $\widetilde{\Hc}$, i.e.,
\[
 \widetilde{\Hc}(z(t))-\widetilde{\Hc}(z(0))
 \leq\int_0^t y(\tau)^\top u(\tau)\dint\tau .
\]

\begin{figure}[tb]
\centering\input{interc.tikz}
\caption{Power-conserving interconnection.}
\label{fig:coupling}
\end{figure}
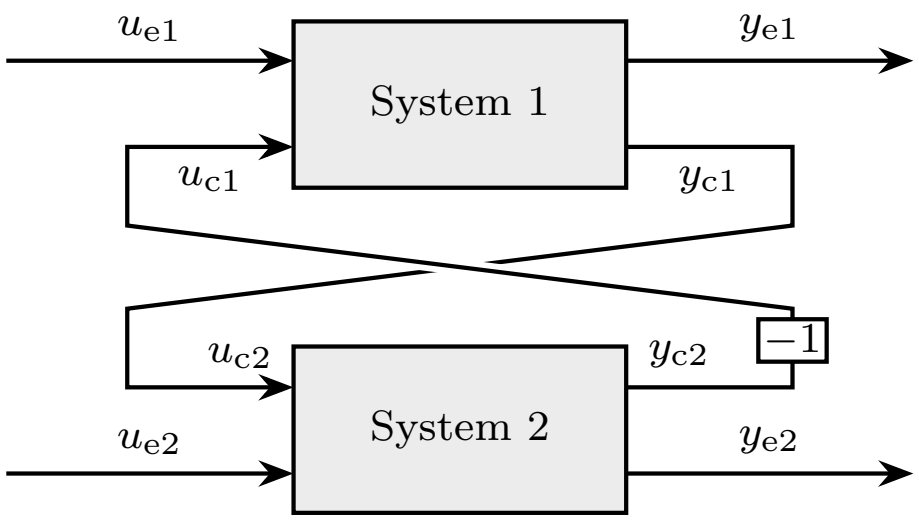
Split the ports of two systems into external and coupling ports, $B_i=[B_{\mathrm e i}\ B_{\mathrm c i}]$, $i=1,2$. Connect them as in Fig.~\ref{fig:coupling} by imposing
\begin{equation}\label{ic}
y_{\mathrm c1}=u_{\mathrm c2},\qquad
u_{\mathrm c1}=-y_{\mathrm c2}.
\end{equation}
In \eqref{ph} this adds the block $-B_{\mathrm c1}B_{\mathrm c2}^\top$ above the diagonal of $\operatorname{diag}(J_1,J_2)$ and its negative transpose below. The coupling powers cancel, so
\[
\ddts\sum_{i=1}^2\widetilde{\Hc}_i(z_i)
=\sum_{i=1}^2\big(y_{\mathrm e i}^\top u_{\mathrm e i}
-e_i(z_i)^\top r_i(E_iz_i,e_i(z_i))\big).
\]
For sufficiently regular PDE solutions the same cancellation holds with duality pairings in place of scalar products.

\section{Electrical circuits}
Consider a connected network of capacitors, inductors and resistors with $m$ terminal pairs. Fix a reference node and let $A_{\rm C},A_{\rm L},A_{\rm R},A_{\rm P}$ be the corresponding reduced incidence matrices. We orient the terminal pairs such that $A_{\rm P}\bm i$ is the vector of injected nodal currents. If $\bm\varphi$ denotes the vector of node potentials, the terminal voltage is $\bm u=A_{\rm P}^\top\bm\varphi$.

We use the charges $\bm q$ and fluxes $\bm\Phi$ as storage variables. For simplicity we assume that the stored energies are nonnegative, continuously differentiable functions of these variables. Write
\[
\bm u_{\rm C}=\nabla\Hc_{\rm C}(\bm q),\quad
\bm i_{\rm L}=\nabla\Hc_{\rm L}(\bm\Phi),\quad
\bm u_{\rm R}=A_{\rm R}^\top\bm\varphi .
\]
For a continuous resistive characteristic $g$ we require $\bm v^\top g(\bm v)\geq0$. Kirchhoff's laws and the constitutive equations yield
\begin{equation}\label{circuit}
\begin{aligned}
 A_{\rm C}\dot{\bm q}
 &=-A_{\rm L}\bm i_{\rm L}-A_{\rm R}g(\bm u_{\rm R})+A_{\rm P}\bm i,\\
 \dot{\bm\Phi}&=A_{\rm L}^\top\bm\varphi,\\
 0&=A_{\rm C}^\top\bm\varphi-\bm u_{\rm C}.
\end{aligned}
\end{equation}
The above equations are closely related to modified nodal
analysis \citep{ho}. Port-Hamiltonian formulations using
charges and magnetic fluxes as additional variables have
been developed in \citep{gernandt,guenther}. An alternative
approach based on magnetic node potentials is presented
in \citep{mona}.

To obtain $\nabla\widetilde{\Hc}(z)=E^\top e(z)$ on the entire domain, we retain the capacitor currents $\bm i_{\rm C}$ as additional variables. Replace $A_{\rm C}\dot{\bm q}$ in \eqref{circuit} by $A_{\rm C}\bm i_{\rm C}$ and append $\dot{\bm q}=\bm i_{\rm C}$. In the order
\[
 z=(\bm q,\bm\Phi,\bm\varphi,\bm i_{\rm C}),\qquad
 e(z)=(\bm u_{\rm C},\bm i_{\rm L},\bm\varphi,\bm i_{\rm C})
\]
we obtain $E=\operatorname{diag}(I,I,0,0)$ and
\[
 J=\begin{bmatrix}
 0&0&0&I\\
 0&0&A_{\rm L}^\top&0\\
 0&-A_{\rm L}&0&-A_{\rm C}\\
 -I&0&A_{\rm C}^\top&0
 \end{bmatrix}.
\]
The only nonzero blocks of $r$ and $B$ are the third ones, $A_{\rm R}g(\bm u_{\rm R})$ and $A_{\rm P}$, respectively. The input is the terminal current $\bm i$ and the output is the terminal voltage $\bm u$. Thus
\begin{equation}\label{cpow}
\ddts(\Hc_{\rm C}+\Hc_{\rm L})
=-\bm u_{\rm R}^\top g(\bm u_{\rm R})+\bm u^\top\bm i .
\end{equation}
Connecting two circuits equates terminal voltages and reverses the entering currents. To apply \eqref{ic}, prescribe the second circuit's voltage. This can affect solvability. For an ideal capacitor, $\dot{\bm q}=\bm i$ and $\bm q=\cC\bm u$. Prescribing $\bm u$ fixes the initial charge and requires differentiation to obtain $\bm i=\cC\dot{\bm u}$. Two isolated capacitors in parallel must have equal initial voltages.

\section{Interconnecting circuits and cables}\label{line}
Consider a single transmission line of length $\ell$. We use the coordinate $s\in(0,\ell)$ and denote the inductance, capacitance, resistance and conductance per unit length by $L,C,R,G$, respectively. For simplicity these are constants with $L,C>0$ and $R,G\geq0$. The flux and charge densities $\psi,q$ determine the current $I=\psi/L$ and voltage $V=q/C$. The telegrapher's equations read
\begin{equation}\label{tel}
 \partial_t\psi=-\partial_s V-RI,\qquad
 \partial_t q=-\partial_s I-GV .
\end{equation}
The energy and the dissipated power are given by
\[\Hc_{\rm T}=\tfrac12\int_0^\ell (L I^2+C V^2)\dint s,\quad
 \Diss_{\rm T}=\int_0^\ell (RI^2+GV^2)\dint s .
\]
Multiplication of the equations in \eqref{tel} by $I$ and $V$, respectively, followed by integration, gives
\[
 \ddts\Hc_{\rm T}=-\Diss_{\rm T}+V(0)I(0)-V(\ell)I(\ell).
\]
The currents entering the line are $I(0)$ and $-I(\ell)$, as in Fig.~\ref{fig:overview}(a). With terminal voltages as line inputs, \eqref{ic} and \eqref{circuit} for $m=2$ give
\begin{equation}\label{lineconnection}
 A_{\rm P}^\top\bm\varphi=
 \left(\begin{smallmatrix}V(0)\\V(\ell)\end{smallmatrix}\right),\qquad
 \bm i=
 \left(\begin{smallmatrix}-I(0)\\\phantom{-}I(\ell)\end{smallmatrix}\right).
\end{equation}
Thus $A_{\rm P}\bm i$ contributes the line currents to the nodal balance. Other terminal pairs can serve as external ports.

Coupling circuits to lines can introduce dynamic boundary conditions and algebraic constraints \citep{gun00,gun01,reis06}. For passivity see \citet{jacob}.
\section{Interconnecting circuits and fields}
Let $\Omega\subset\R^3$ be a bounded Lipschitz domain
and let $V$ be a closed subspace of $H(\curl,\Omega)$
such that
\[
 H_0(\curl,\Omega)\subseteq V\subseteq H(\curl,\Omega).
\]
For a perfectly conducting boundary take $V=H_0(\curl,\Omega)$. On $X=L^2(\Omega)^3$ the operator $C:X\supset V\to X$, $C\bm w=\curl\bm w$, is densely defined and closed since its graph norm is the $H(\curl,\Omega)$ norm on $V$. With $V\subset X\subset V'$ we define $C':X\to V'$ by
$\langle C'\bm H,\bm w\rangle=(\bm H,C\bm w)_X$.
The Hilbert space adjoint $C^*$ is the restriction of $C'$ to $\{\bm H\in X\mid C'\bm H\in X\}$.
We specify a port with $m$ currents by choosing
\[
 K\in\mathcal L(V,\R^m),\qquad
 \langle K'\bm i,\bm w\rangle=\bm i^\top K\bm w .
\]
The operator $K$ extends to a bounded operator on the
electric energy space $X$ if and only if it admits a
representation in terms of winding profiles
\begin{equation}\label{winding}
 (K\bm w)_j=(\bm\chi_j,\bm w)_X,\qquad \bm\chi_j\in X .
\end{equation}
Then $K'\bm i=\sum_j\bm\chi_j i_j$ is a volume current density. For a closed winding we use compactly supported solenoidal profiles including the return path and account for winding resistance in the circuit \citep{winding}.

For a surface port take a Lipschitz subdomain $U\subseteq\Omega$ and a nonzero constant vector $\bm a$. Set
\begin{equation}\label{surfaceport}
 K\bm w=\int_U\bm a\cdot\curl\bm w\dint\xi .
\end{equation}
Then $K'1=C'(\mathbf 1_U\bm a)$. For smooth fields Green's formula gives
\[
 K\bm w=\int_{\partial U}(\bm a\times\bm n_U)\cdot\bm w\dint S
\]
with outward normal $\bm n_U$. This describes an interface port for $\overline U\subset\Omega$ and a boundary port for $U=\Omega$, $V=H(\curl,\Omega)$. In both cases $K'1\in V'\setminus X$. The boundary functional vanishes on $H_0(\curl,\Omega)$.

Both \eqref{winding} with solenoidal profiles and \eqref{surfaceport} annihilate $\nabla H_0^1(\Omega)$, as required for solenoidal impressed currents. The full Maxwell analysis only requires $K\in\mathcal L(V,\R^m)$.

\subsection{A functional port for the full Maxwell equations}
Let $\epsilon,\mu$ be bounded, symmetric, uniformly positive definite material tensors and $\sigma$ a bounded symmetric positive semidefinite conductivity, all independent of time. With $\bm D=\epsilon\bm E$ and $\bm B=\mu\bm H$ we consider
\[
\begin{aligned}
 \partial_t\bm D&=C'\bm H-\sigma\bm E-K'\bm i_{\rm F}
                    &&\text{in } V',\\
 \partial_t\bm B&=-C\bm E &&\text{in } X,\\
 \bm u_{\rm F}&=-K\bm E &&\text{in }\R^m .
\end{aligned}
\]
Here $\bm i_{\rm F}$ is the input and $\bm u_{\rm F}$ is the voltage conjugate to the prescribed current distribution. A physical terminal model requires additional information about the contacts \citep{hiptmair,ece22,ece}. The field energy is
\[
 \Hc_{\rm F}=\tfrac12\big((\bm D,\bm E)_X+(\bm B,\bm H)_X\big).
\]
Testing with $\bm E\in V$ and $\bm H\in X$ for sufficiently regular solutions gives
\begin{equation}\label{fieldpower}
 \ddts\Hc_{\rm F}=-(\sigma\bm E,\bm E)_X
                   +\bm u_{\rm F}^\top\bm i_{\rm F}.
\end{equation}
For a port-Hamiltonian formulation with boundary control and observation see \citet[Section~4.5]{schaller}. For structure-preserving discretisation see \citet{kotyczka} in general and \citet{farle,haine} for Maxwell's equations.

For classical solutions, Amp\`ere's law requires
\[
 C'\bm H-K'\bm i_{\rm F}\in X.
\]
For \eqref{surfaceport} this is equivalent to
\[
 \bm H-\mathbf 1_U\bm a\,i_{\rm F}
 \in\operatorname{dom}C^*.
\]
Since $\operatorname{dom}C^*\subseteq H(\curl,\Omega)$, continuity of the corrected field's tangential trace across an interior interface gives
\[
 \bm n_U\times(\bm H_{\rm in}-\bm H_{\rm out})
 =i_{\rm F}\bm n_U\times\bm a
 \quad\text{on }\partial U,
\]
where the subscripts refer to the interior and
exterior traces with respect to $U$.
For $U=\Omega$ and $V=H(\curl,\Omega)$, we have
$\operatorname{dom}C^*=H_0(\curl,\Omega)$, and
the corresponding boundary condition reads
\[
 \bm n\times\bm H
 =i_{\rm F}\bm n\times\bm a
 \quad\text{on }\partial\Omega.
\]
The balance \eqref{fieldpower} establishes passivity but gives no $L^2$ bound on the voltage for prescribed currents. For the linear systems considered here, well-posedness means that for every $T>0$ the solution map $(x_0,u)\mapsto(x,y)$ be well-defined and bounded from
\[
 \mathcal X\times L^2(0,T;U)
 \quad\text{to}\quad C([0,T];\mathcal X)\times L^2(0,T;Y),
\]
where $\mathcal X$, $U$ and $Y$ are the state, input and output spaces.

With the field as System~1 and the voltage-driven circuit \eqref{circuit} as System~2, \eqref{ic} gives $\bm i=-\bm i_{\rm F}$ and $\bm u=A_{\rm P}^\top\bm\varphi=-K\bm E$.
The coupling powers in \eqref{cpow} and \eqref{fieldpower} cancel. See \citet{bed} for finite element coupling and \citet{cortes} for index analysis after discretisation.

\subsection{An inductive circuit}
For a series circuit with symmetric matrices $\cL>0$, $\cR\geq0$ and applied voltage $\bm v$ we have
\[
 \cL\dot{\bm i}_{\rm F}+\cR\bm i_{\rm F}-K\bm E=\bm v .
\]
The circuit stores the energy $\bm i_{\rm F}^\top\cL\bm i_{\rm F}/2$.
To realise the coupled equations, define the densely defined operator
\[
 D:X\supset V\to X\times\R^m,\qquad
 D\bm E=\begin{pmatrix} C\bm E\\-K\bm E\end{pmatrix}.
\]
Its graph norm is equivalent to the norm of $V$, so $D$ is closed. Its Hilbert space adjoint acts by
\[
 D^*(\bm H,\bm i_{\rm F})=C'\bm H-K'\bm i_{\rm F}
\]
on precisely those pairs in $X\times\R^m$ for which this difference belongs to $X$. Neither summand needs to belong to $X$ separately. For the surface distribution above, for instance, take $\bm H=\mathbf 1_U\bm a$ and $i_{\rm F}=1$. Then the two singular terms cancel.

Writing $z=(\bm E,\bm H,\bm i_{\rm F})$, we obtain
\[
 P\dot z=(J-R)z+(0,0,\bm v),\qquad
 J=\begin{bmatrix}0&D^*\\-D&0\end{bmatrix},
\]
where $P=\operatorname{diag}(\epsilon,\mu,\cL)$ and $R=\operatorname{diag}(\sigma,0,\cR)$. Since $D$ is closed and densely defined, $J$ is skew-adjoint on $V\times\operatorname{dom}D^*$. Hence $P^{-1}J$ is skew-adjoint for the inner product $(P\cdot,\cdot)$. Adding the bounded dissipative operator $-P^{-1}R$ gives a generator of a contraction semigroup. The external input $\bm v$ and output $\bm i_{\rm F}$ now act through bounded operators, even though $K$ need not extend to $X$.

\subsection{A resistive circuit}\label{sec:res}
Set $\cL=0$ and assume $\cR>0$. The current is now an algebraic variable. Eliminating it gives
\begin{equation}\label{fullM}
\begin{aligned}
 \bm i_{\rm F}&=\cR^{-1}(\bm v+K\bm E),\\
 \epsilon\partial_t\bm E&=C'\bm H-M\bm E-K'\cR^{-1}\bm v,\\
 M&=\sigma+K'\cR^{-1}K\in\mathcal L(V,V').
\end{aligned}
\end{equation}
In particular,
\[
 \langle M\bm w,\bm w\rangle
 =\|\sigma^{1/2}\bm w\|_X^2+|\cR^{-1/2}K\bm w|^2 .
\]
For $\bm v=0$ this is the dissipated power at $\bm w=\bm E$.

Set $e=\cR^{1/2}\bm i_{\rm F}$ and $f=\cR^{-1/2}\bm u_{\rm F}$, so $e^\top f=\bm i_{\rm F}^\top\bm u_{\rm F}$. The external Cayley transform of \citet[Eq.~(1.11)]{sw12} gives
\[
 u_{\rm s}=\tfrac{e+f}{\sqrt2}=\tfrac{\cR^{-1/2}\bm v}{\sqrt2},
 \qquad y_{\rm s}=\tfrac{e-f}{\sqrt2}.
\]
For diagonal $\cR$ these are the power waves of \citet{kuro} up to normalisation and the sign of the reflected wave. The applied voltage fixes the incoming wave. The measured current is recovered from
$\bm i_{\rm F}=\cR^{-1/2}(u_{\rm s}+y_{\rm s})/\sqrt2$.

More precisely, use the state $(\bm H,\bm E)$ in $X_\mu\times X_\epsilon$, where the subscripts denote the energy weights. In \citet[Theorem~1.1]{sw12} take $E_0=V$, $U=\R^m$ and
\[
 L=\mu^{-1}C,\quad K_{\rm s}=-\sqrt2\,\cR^{-1/2}K,
 \quad G=-\sigma:V\to V'.
\]
The pivot embedding $X_\epsilon\hookrightarrow V'$ maps $\bm E$ to $\epsilon\bm E$. The dual operator of $L:V\to X_\mu$ satisfies $\langle L^*\bm H,\bm w\rangle=(\bm H,L\bm w)_{X_\mu}=\langle C'\bm H,\bm w\rangle$. The graph norm of $(L,K_{\rm s})$ is equivalent to the norm of $V$, so this column is closed. Moreover,
\[
 G-\tfrac12 K_{\rm s}'K_{\rm s}=-M,\qquad
 K_{\rm s}'u_{\rm s}=-K'\cR^{-1}\bm v .
\]
Since $y_{\rm s}=u_{\rm s}-K_{\rm s}\bm E$, the output also agrees with their formulation. Thus well-posedness and scattering passivity of \eqref{fullM} with Faraday's law follow directly from their theorem, as does contraction of the zero-input semigroup. The Maxwell examples of \citet[Example~2.6]{sw12} and \citet{ws13} use tangential boundary traces. Here any $K\in\mathcal L(V,\R^m)$ defines a circuit port.

Scattering passivity follows directly from \eqref{fieldpower} since $\ddts\Hc_{\rm F}\leq\bm u_{\rm F}^\top\bm i_{\rm F}=\tfrac12(|u_{\rm s}|^2-|y_{\rm s}|^2)$. In circuit variables, Young's inequality yields
\[
 2\Hc_{\rm F}(t)+\int_0^t|\cR^{1/2}\bm i_{\rm F}|^2\dint\tau
 \leq 2\Hc_{\rm F}(0)+\int_0^t|\cR^{-1/2}\bm v|^2\dint\tau .
\]
The estimate extends by density to energy initial data and square-integrable applied voltages. The current is then an $L^2$ output even if $K\bm E(t)$ cannot be evaluated pointwise on the energy space.

For \eqref{surfaceport} with $U=\Omega$ and $V=H(\curl,\Omega)$, classical solutions satisfy the nonlocal boundary condition
\[
 \bm n\times\bm H
 =\cR^{-1}(v+K\bm E)\,\bm n\times\bm a .
\]
The feedback thus acts through a single scalar boundary measurement.
\subsection{Magnetoquasistatic approximation}
Let $\bm B(0)=C\bm A_0$ with $\bm A_0\in V$. For regular solutions set $\bm A(t)=\bm A_0-\int_0^t\bm E(\tau)\dint\tau$. Faraday's law gives $\bm B=C\bm A$ with $\partial_t\bm A(0)=-\bm E(0)$, and \eqref{fullM} becomes
\[
 \epsilon\partial_t^2\bm A+M\partial_t\bm A
 +C'\mu^{-1}C\bm A=K'\cR^{-1}\bm v .
\]
Neglecting displacement current removes the first term. For a different approximation retaining part of this current see \citet{darwin}. Thus the same $M$ which describes dissipation in the autonomous Maxwell problem now multiplies the highest time derivative. If $\sigma$ vanishes on an open set, infinitely many test fields supported there belong to $\ker K$ and hence to $\ker M$.

With magnetic reluctivity $\nu$, the magnetoquasistatic (MQS) equations read
\[
\begin{aligned}
 \sigma\partial_t\bm A+C'\bm H&=K'\bm i_{\rm F},\\
 \bm H&=\nu(\cdot,|C\bm A|)C\bm A,\\
 \ddts K\bm A+\cR\bm i_{\rm F}&=\bm v .
\end{aligned}
\]
Adding $\nabla\phi\in V$ to $\bm A$ leaves the flux linkage $K\bm A$ unchanged if $K\nabla\phi=0$. For smooth solutions the magnetic energy
\[
 \Hc_{\rm M}(\bm A)=\int_\Omega\int_0^{|C\bm A(\xi)|}
       \nu(\xi,s)s\dint s\dint\xi
\]
satisfies
\[
 \ddts\Hc_{\rm M}=\bm i_{\rm F}^\top\bm v
 -\bm i_{\rm F}^\top\cR\bm i_{\rm F}
 -\|\sigma^{1/2}\partial_t\bm A\|_X^2 .
\]

For the MQS solution theory we take $V=H_0(\curl,\Omega)$, use \eqref{winding} and impose the gauge and data assumptions of \citet{chill}. In particular, $\sigma=\sigma_C\mathbf 1_{\Omega_C}$ with $\sigma_C>0$ in the conducting region $\Omega_C$, and $s\mapsto\nu(\xi,s)s$ is uniformly strongly monotone and Lipschitz continuous. A gauge-fixed differential-algebraic gradient formulation yields existence, uniqueness and regularity for square-integrable voltage inputs. \citet{stykel} establish the energy balance, passivity and solution estimates. These results do not directly cover arbitrary $K\in\mathcal L(V,\R^m)$. For regularisation and reduction after discretisation see \citet{kerler}.

\section{Interconnecting cables and fields}
We now couple the line of Section~\ref{line} to its exterior electromagnetic field. For excitation by a prescribed field see \citet{agrawal,rachidi}. Here the line also acts on the field. We follow \citet{clemens,skrepek} and present the coupling for a single straight cable. The general model allows for several curved cables.

\subsection{Two kinds of ports on the same line}
Let $I_{\ext}$ be a distributed current input. In the charge balance we replace $I$ by the total current
$I_{\rm tot}=I+I_{\ext}$, keeping the constitutive law $\psi=LI$. Thus
\[
\begin{aligned}
 \partial_t\psi&=-\partial_s V-RI,\\
 \partial_t q&=-\partial_s I_{\rm tot}-GV .
\end{aligned}
\]
The spatial derivatives in the local power balance satisfy
\begin{align*}
 -I\partial_s V-V\partial_s I_{\rm tot}
 &=-\partial_s(VI_{\rm tot})+I_{\ext}\partial_s V .
\end{align*}
Consequently, with $E_{\ext}=\partial_s V$,
\[
\begin{aligned}
 \ddt\Hc_{\rm T}
 &=-\Diss_{\rm T}-[VI_{\rm tot}]_0^\ell
   +\int_0^\ell E_{\ext} I_{\ext}\dint s .
\end{aligned}
\]
Thus the distributed output is $\partial_s V$, while the terminal power involves $I_{\rm tot}$. For smooth solutions, using $I$ alone would in general omit $-[VI_{\ext}]_0^\ell$.

\subsection{The lateral surface as an interface}
In Fig.~\ref{fig:overview}(d) the cable has radius $a$ and axial unit vector $\bm e_s$. In cylindrical coordinates the unit normal of the exterior field domain on the cable mantle $\Gamma$ is $\bm n=-\bm e_r$. We take $\bm e_r,\bm e_\theta,\bm e_s$ to be positively oriented. The electric field is assumed to have tangential component
\begin{equation}\label{polar}
 \bm E_\tau|_\Gamma=E_{\ext}(s)\bm e_s .
\end{equation}
In particular the axial electric field is independent of the angular variable. We orient the circulation in the positive $\theta$ direction, so the magnetic coupling condition reads
\begin{equation}\label{mag}
 I_{\ext}(s)=\int_0^{2\pi} H_\theta(s,\theta)a\dint\theta .
\end{equation}
Here $H_\theta=\bm H\cdot\bm e_\theta$. The opposite path orientation in \citet{clemens} gives circulation $-I_{\ext}$. In the exterior domain $\Omega$ we use
\[
 \partial_t\bm D=\curl\bm H-\sigma\bm E,\qquad
 \partial_t\bm B=-\curl\bm E
\]
with \eqref{polar} on $\Gamma$ and $\bm E_\tau=0$ on the remaining boundary. For smooth fields, integration by parts gives the power entering the field through $\Gamma$,
\begin{align*}
 P_\Gamma
 &=\int_\Gamma \bm E_\tau\cdot(\bm n\times\bm H)\dint S\\
 &=-\int_0^\ell E_{\ext}(s)
        \int_0^{2\pi}H_\theta(s,\theta)a\dint\theta\dint s .
\end{align*}
Thus $P_\Gamma=-\int_0^\ell E_{\ext} I_{\ext}\dint s$. The line has coupling input $I_{\ext}$ and output $E_{\ext}$. The field has coupling input $E_{\ext}$ and output equal to the negative circulation of $\bm H$. These variables satisfy precisely \eqref{ic}. Adding the two balances gives
\[
 \ddts(\Hc_{\rm T}+\Hc_{\rm F})
 =-\Diss_{\rm T}-(\sigma\bm E,\bm E)_X
   -[VI_{\rm tot}]_0^\ell .
\]
In particular, the coupled field and cable can again be connected to a circuit via \eqref{lineconnection}, with $I$ replaced by $I_{\rm tot}$.

Extending $E_{\ext}$ uniformly around each cross-section and integrating $H_\theta$ around its circumference are adjoint operations under the power pairing \citep{mixed}. For curved cables the geometry also determines the direction and magnitude of the tangential field.

\subsection{Boundary damping and well-posedness}
Green's formula gives the tangential trace pairing. The endpoint maps for $V$ and $I_{\rm tot}$ extend by graph-norm continuity \citep{skrepek}. Separate endpoint traces of $I$ and $I_{\ext}$ are unnecessary. For one cable write
\[
 v_\partial=\left(\begin{smallmatrix}V(0)\\V(\ell)\end{smallmatrix}\right),\qquad
 i_\partial=\left(\begin{smallmatrix}\phantom{-}I_{\rm tot}(0)\\-I_{\rm tot}(\ell)\end{smallmatrix}\right).
\]
After rescaling to unit length, \citet[Eq.~(29)]{skrepek} use $(P i_\partial,P v_\partial)$ with $P=\operatorname{diag}(1,-1)$. We use $(v_\partial,i_\partial)$ throughout. 

For $A,B\in\R^{2\times2}$ with $[\,A\ B\,]$ of full row rank and $W_C\in\R^{p\times4}$, define the terminal input and output by
\[
 u=A v_\partial+B i_\partial,\qquad
 y=W_C\left(\begin{smallmatrix}v_\partial\\i_\partial\end{smallmatrix}\right).
\] 
Under the geometric and material assumptions of \citet[Theorems~4.12 and~5.6]{skrepek}, $S=AB^\top+BA^\top\geq0$ yields a contraction semigroup for the homogeneous problem in the energy norm. If $S>0$, the system is well-posed for \emph{every} observation matrix $W_C$.

To illustrate the role of boundary damping, let $S>0$.
Then $A$ is invertible since $S$ vanishes as a quadratic
form on $\ker A^\top$. With $q_\partial=A^{-\top}i_\partial$,
completing the square gives
\[
\begin{aligned}
 v_\partial^\top i_\partial
 &=q_\partial^\top u-\tfrac12 q_\partial^\top S q_\partial\\
 &=\tfrac12|S^{-1/2}u|^2
   -\tfrac12|S^{1/2}q_\partial-S^{-1/2}u|^2 .
\end{aligned}
\]
The incoming and outgoing waves are $S^{-1/2}u$ and $S^{1/2}q_\partial-S^{-1/2}u$, respectively. If $A=I$ and $B=Z=Z^\top>0$, then $S=2Z$ and the two variables coincide with those of Section~\ref{sec:res} for a series resistance $Z$.

Integrating the power balance bounds the outgoing wave in $L^2(0,T)$ in terms of the initial state and input. This controls $q_\partial$, hence $i_\partial=A^\top q_\partial$ and $v_\partial=A^{-1}(u-Bi_\partial)$, yielding the estimate for any $W_C$. For prescribed terminal voltages ($A=I$, $B=0$), $S=0$ and the argument fails.

\begin{table}[tb]
\centering
\caption{Coupling ports before elimination of the internal variables.}
\label{tab:ports}
\small
\begin{tabular}{@{}lll@{}}
\hline
Subsystems & Equations & Coupling quantities\\
\hline
Two circuits & DAE--DAE & Terminal variables\\
Circuit, line & DAE--PDE & Endpoint traces\\
Circuit, Maxwell & DAE--PDE & Field functionals, currents\\
Circuit, MQS & DAE--PDAE & Flux rates, currents\\
Line, Maxwell & PDE--PDE & Surface traces, circulation\\
\hline
\end{tabular}
\end{table}
\section{Conclusions}
The port-Hamiltonian framework provides a common
approach to interconnecting electromagnetic systems
governed by different types of equations.
The power balance identifies suitable coupling
variables, ranging from terminal voltages and currents
to boundary traces and distributed quantities
(Table~\ref{tab:ports}).

Power-conserving interconnection preserves passivity.
For resistively terminated Maxwell systems and
radiating cables, dissipation at the ports can
also be exploited to establish well-posedness.
\section*{Acknowledgments}
This work was funded by the Deutsche Forschungsgemeinschaft (DFG, German
Research Foundation) -- Project-ID 531152215 -- CRC 1701 ``Port-Hamiltonian
Systems''.

\def\doi#1.{}
\bibliography{references}
\end{document}

%% file: overview.tikz
\begingroup
\definecolor{ink}{HTML}{182C3B}%
\definecolor{el}{HTML}{175696}%
\definecolor{mag}{HTML}{AE3544}%
\definecolor{port}{HTML}{006F68}%
\definecolor{rulec}{HTML}{B5C9CD}%
\definecolor{metal}{HTML}{B9CCD5}%

\begin{tikzpicture}[
    x=1mm,
    y=1mm,
    font=\small,
    text=ink,
    draw=ink,
    line cap=round,
    line join=round,
    line width=.53pt,
    >=Stealth,
    arr/.style={
        -{Stealth[length=1.65mm,width=1.22mm]},
        line width=.73pt
    },
    flow/.style={arr,draw=port},
    electric/.style={arr,draw=el},
    flux/.style={arr,draw=mag},
    lab/.style={inner sep=.65mm},
    every node/.style={inner sep=.55mm}
]

\path[use as bounding box] (0,0) rectangle (180,96);

\draw[rulec,line width=.38pt]
    (90,1)--(90,95)
    (0,48)--(180,48);


\newcommand{\ovheading}[3]{
    \node[anchor=west,font=\bfseries]
        at (0,42.7)
        {\textcolor{port}{(#1)}\enspace #2};
    \node[anchor=east,text=port,font=\sffamily\footnotesize]
        at (86,42.7) {#3};
}

\newcommand{\ovsource}[1]{
    \draw (5,13)--(5,31)
          (5,22) circle (3.4);
    \fill[white] (5,22) circle (3.28);
    \draw (4.25,23.5)--(5.75,23.5)
          (5,22.75)--(5,24.25)
          (4.25,20.5)--(5.75,20.5);
    \node[left,el] at (1.4,22) {$#1$};
}

\newcommand{\ovres}[3]{
    \draw[fill=white]
        (#1-3.6,#2-1.25)
        rectangle
        (#1+3.6,#2+1.25);
    \node[above] at (#1,#2+1.5) {$#3$};
}

\newcommand{\ovtap}[1]{
    \foreach \y in {13,31}
        \filldraw[
            fill=white,
            draw=port,
            line width=.82pt
        ] (#1,\y) circle (.78);
}

\newcommand{\ovload}[2]{
    \draw (#1,13)--(#1,31);
    \draw[fill=white]
        (#1-1.25,18.3)
        rectangle
        (#1+1.25,25.7);
    \node[right] at (#1+1.5,22) {$#2$};
}

\newcommand{\ovroweq}[1]{
    \node at (43,4.7) {$#1$};
}


\begin{scope}[shift={(0,48)}]

\ovheading{a}{Circuit and cable}{DAE--PDE}

\ovsource{v}

\draw (5,31)--(18,31)
      (29.2,31)--(77,31)
      (5,13)--(77,13);

\ovres{12}{31}{R}

\foreach \j in {0,...,3}
    \draw (18+2.8*\j,31)
        arc[start angle=180,end angle=0,radius=1.4mm];

\node[above] at (23.6,32.6) {$L$};

\draw (32,31)--(32,23)
      (32,21)--(32,13);

\foreach \y in {21,23}
    \draw[line width=1pt] (29.5,\y)--(34.5,\y);

\node[left] at (29.5,22) {$C$};

\foreach \y in {13,31}{
    \fill (32,\y) circle (.55);
    \draw[el,line width=1.4pt]
        (39,\y)--(69,\y);
    \draw[el!35!white,line width=.35pt]
        (39,\y+.12)--(69,\y+.12);
}

\ovload{77}{R_{\rm L}}

\foreach \x/\v in {39/0,69/\ell}{
    \draw[electric]
        (\x,29.3)--(\x,14.7)
        node[midway,right,el,
             xshift={\x==69 ? -10mm : 0mm}]
        {$V(\v)$};
    \ovtap{\x}
}

\draw[flow]
    (39.9,31)--(47,31)
    node[midway,above,port] {$I(0)$};

\draw[flow]
    (68.1,31)--(61,31)
    node[midway,above,port] {$-I(\ell)$};

\draw[arr,ink!65]
    (50,22)--(57,22)
    node[midway,above] {$s$};

\ovroweq{
    P_{\rm line}=V(0)I(0)-V(\ell)I(\ell)
}

\end{scope}


\begin{scope}[shift={(94,48)}]

\ovheading{b}{Circuit and Maxwell field}{DAE--PDE}

\ovsource{v}

\draw[
    fill=el!3,
    draw=metal,
    rounded corners=2mm
]
    (32,8.6) rectangle (84,36.8);

\node[el] at (80,33.6) {$\Omega$};

\draw (5,31)--(42,31)--(44,28)
      (5,13)--(69.5,13)--(69.5,16);

\ovres{16}{31}{\mathcal R}

\draw[flow]
    (21,31)--(27.5,31)
    node[midway,above,port] {$i_{\rm F}$};

\draw[electric]
    (29,29)--(29,15)
    node[midway,left,el] {$u_{\rm F}$};

\ovtap{29}

\foreach \y in {1,-1}{

    \draw[mag!70,line width=.42pt]
        (42,22)
        .. controls (26,22+10*\y)
        and (57,22+16*\y)
        .. (70,22+10*\y)
        .. controls (83,22+6*\y)
        and (81,22)
        .. (70,22);

    \draw[mag!70,line width=.42pt]
        (42,22)
        .. controls (31,22+7*\y)
        and (57,22+13*\y)
        .. (70,22+8*\y)
        .. controls (79,22+5*\y)
        and (78,22)
        .. (70,22);

    \draw[flux]
        (60,22+11.86*\y)--(55,22+12.02*\y);
}

\foreach \j in {0,...,7}
    \draw[el!60,line width=1.15pt]
        (45.5+3*\j,16)
        .. controls (50+3*\j,16)
        and (51+3*\j,28)
        .. (47+3*\j,28);

\draw[flux] (36,22)--(81,22);

\node[mag] at (81,24.5) {$\bm B$};

\foreach \j in {0,...,8}
    \draw[el,line width=1.35pt]
        (44+3*\j,28)
        .. controls (40+3*\j,28)
        and (41+3*\j,16)
        .. (45.5+3*\j,16);

\ovroweq{
    u_{\rm F}=-K\bm E,
    \qquad
    P_{\rm F}=u_{\rm F}i_{\rm F}
}

\end{scope}


\begin{scope}

\ovheading{c}{Circuit and MQS field}{DAE--PDAE}

\ovsource{v}

\draw (5,31)--(29,31)
      (5,13)--(29,13)
      (56,31)--(76,31)
      (56,13)--(76,13);

\ovres{14}{31}{R_1}

\ovload{76}{R_{\rm L}}

\draw[flow]
    (17.9,31)--(21.9,31)
    node[midway,above,port] {$i_1$};

\draw[flow]
    (70.9,31)--(64.5,31)
    node[midway,above,port] {$i_2$};

\foreach \x/\k in {23/1,63/2}{
    \draw[electric]
        (\x,29.3)--(\x,14.7)
        node[midway,right,el,
             xshift={\x==23 ? -7.3mm : 0mm}]
        {$u_{\k}$};
    \ovtap{\x}
}

\draw[
    draw=ink!70,
    fill=metal!40,
    even odd rule
]
    (29,9.5) rectangle (56,34.5)
    (36,15.5) rectangle (49,28.5);

\draw[draw=ink!70,fill=metal]
    (29,34.5)--(31,36)--(58,36)--(56,34.5)--cycle
    (56,34.5)--(58,36)--(58,11)--(56,9.5)--cycle
    (36,15.5)--(38,17)--(38,28.5)--(36,28.5)--cycle;

\draw[mag,line width=.78pt,rounded corners=2mm]
    (32.5,12.5) rectangle (52.5,31.5);

\draw[flux] (39,31.5)--(46,31.5);

\draw[flux] (46,12.5)--(39,12.5);

\node[mag] at (43,22) {$\Phi$};

\foreach \x/\d in {32.5/-1,52.5/1}{

    \begin{scope}[shift={(\x,0)},xscale=\d]

    \draw[el,line width=1.3pt,rounded corners=.8mm]
        (3.5,31)--(5.2,31)--(5.2,28);

    \draw[el,line width=1.3pt,rounded corners=.8mm]
        (5.2,16)--(5.2,13)--(3.5,13);

    \foreach \j in {0,...,4}{

        \begin{scope}[shift={(0,-2.4*\j)}]

        \draw[el!65!black,line width=1.3pt]
            (-5.1,26.8)
            .. controls (-5.8,26.65)
            and (-5.8,25.9)
            .. (-3.55,25.9)
            (3.55,26.45)
            .. controls (5.4,26.45)
            and (5.7,26.1)
            .. (5.2,25.6);

        \draw[el,line width=1.65pt]
            (5.2,28)
            .. controls (5.2,27.5)
            and (-4.2,27.3)
            .. (-5.1,26.8);

        \end{scope}
    }

    \end{scope}
}

\ovroweq{
    \bm u_{\rm F}=K\partial_t\bm A,
    \qquad
    P_{\rm F}=\bm u_{\rm F}^{\top}\bm i_{\rm F}
}

\end{scope}


\begin{scope}[shift={(94,0)}]

\ovheading{d}{Cable and Maxwell field}{PDE (1D)--PDE (3D)}

\fill[el!3,rounded corners=2mm]
    (1,8.6) rectangle (84,36.8);

\node[el] at (79,33.4) {$\Omega$};

\foreach \x in {21,42,63}
    \draw[mag,dashed,line width=.55pt]
        (\x,34) arc(90:-90:5mm and 12mm);

\draw[
    draw=ink!75,
    top color=metal!75,
    bottom color=metal,
    middle color=white
]
    (10,27.2)--(73,27.2)
    --(73,16.8)--(10,16.8)
    arc(270:90:2.4mm and 5.2mm)
    --cycle;

\draw[fill=metal,draw=ink!70]
    (73,22) ellipse(2.4mm and 5.2mm);

\draw[fill=white]
    (73,22) ellipse(1.7mm and 3.9mm);

\fill[el]
    (73,22) ellipse(.85mm and 2.2mm);

\foreach \x in {21,42,63}{

    \draw[mag,line width=.72pt]
        (\x,34) arc(90:270:5mm and 12mm);

    \draw[flux]
        (\x,34) arc(90:185:5mm and 12mm);
}

\draw[electric]
    (23,27.2)--(36,27.2)
    node[midway,above,el] {$E_{\rm ext}$};

\draw[electric]
    (44,27.2)--(57,27.2);

\node[mag] at (12,31.6) {$H_\theta$};

\draw[flow]
    (43,22)--(55,22)
    node[midway,below,port] {$I_{\rm tot}$};

\node at (27,21.7) {$V,\ I$};

\draw[arr,ink!70]
    (68,11.3)--(80,11.3)
    node[midway,above] {$s$};

\ovroweq{
    P_{\rm line,lat}
    =\int_0^\ell
    E_{\rm ext}(s)\,I_{\rm ext}(s)\,\mathrm ds
}

\end{scope}

\end{tikzpicture}%
\endgroup%

%% file: interc.tikz
\begin{tikzpicture}[>=Stealth,thick,font=\small]
\foreach \i/\a/\b in {1/0/1,2/-2.15/-1}{
\draw[fill=gray!15] (-1.1,\a-.55) rectangle (1.1,\a+.55);
\node at (0,\a) {System \i};
\draw[->] (-3,\a+.29*\b) -- node[above] {$u_{\mathrm e\i}$} (-1.1,\a+.29*\b);
\draw[->] (1.1,\a+.29*\b) -- node[above] {$y_{\mathrm e\i}$} (3,\a+.29*\b);
}
\draw[->] (1.1,-.28)
 -- node[below] {$y_{\mathrm c1}$} (2.2,-.28)
 -- (2.2,-.8)
 -- (-2.2,-1.35)
 -- (-2.2,-1.87)
 -- node[above,pos=.68] {$u_{\mathrm c2}$} (-1.1,-1.87);
\draw[white,line width=3pt] (2.2,-1.35)--(-2.2,-.8);
\draw[->] (1.1,-1.87)
 -- node[above,pos=.32] {$y_{\mathrm c2}$} (2.2,-1.87)
 -- (2.2,-1.35)
 -- (-2.2,-.8)
 -- (-2.2,-.28)
 -- node[below] {$u_{\mathrm c1}$} (-1.1,-.28);
\node[draw,fill=white,inner sep=1pt] at (2.2,-1.56) {$-1$};
\end{tikzpicture}